\documentclass[11pt,a4paper]{amsart}
\usepackage{xcolor}

\usepackage{amsmath,amssymb,amsthm}
\usepackage[margin=27mm]{geometry}
\usepackage[hidelinks]{hyperref}
\newtheorem{theorem}{Theorem}[section]
\newtheorem{lemma}[theorem]{Lemma}
\newtheorem{corollary}[theorem]{Corollary}

\theoremstyle{definition}\newtheorem{example}[theorem]{Example}
\newcommand{\Z}{\mathbb Z}
\newcommand{\A}{\mathcal A}
\newcommand{\E}{\mathcal E}
\newcommand{\C}{\mathcal C}
\newcommand{\id}{\mathrm{id}}
\newcommand{\Ext}{\operatorname{Ext}}
\newcommand{\im}{\operatorname{im}}
\title[Relative Homology Self-Closeness Numbers]
{Relative Homology Self-Closeness Numbers
	and Compatibility in Cofibration Sequences}
\begin{document}
\author{Yang Bai}
\address{School of Mathematical Sciences,
	Nankai University,
	Tianjin 300071, People's Republic of China}

\email{1687694204@qq.com}

\author{Xiugui Liu}
\address{School of Mathematical Sciences and LPMC,
	Nankai University,
	Tianjin 300071, People's Republic of China}

\email{xgliu@nankai.edu.cn}

\author{Chaoshun Yang}
\address{School of Mathematical Sciences,
	Nankai University,
	Tianjin 300071, People's Republic of China}
	
\email{1296736185@qq.com}
\begin{abstract}
In this paper, we study the relative homology self-closeness
numbers of maps between simply connected CW complexes.
We first compare them with their homotopy counterparts and
show that their difference is at most one. They coincide for
spaces of finite type, whereas every pair $(n,n+1)$ with
$n\geq 3$ can be realized in general.

For a cofibration sequence $B\xrightarrow{i}X\xrightarrow{q}C$,
we introduce a compatibility index $c(i,q)$ by considering
whether a self-map $h$ of $X$ satisfying $qh\simeq q$ can be
extended to a self-map of the cofibration sequence inducing
a homology equivalence on $C$. We establish the sharp upper
bound
\[
N_{L,*}(q)\leq\max\{N_*(B),c(i,q)\}.
\]
If $i$ admits a left homotopy inverse, we prove that $N_{L,*}(q)\leq N_*(B)$ even when the compatibility index is infinite.

We then ask which triples $(N_L(q),N_{L,*}(q),c(i,q))$ can be realized.
To prescribe the
compatibility index while keeping the two relative
self-closeness numbers fixed, we construct a class of
cofibration sequences using homology truncations.
For these sequences, we characterize the compatibility
condition in terms of isomorphisms on low-dimensional
homology groups and the vanishing of an obstruction class
in an $\operatorname{Ext}$ group.
Combining these examples with separate constructions for the zero and infinite indices, we determine all
realizable triples for which both relative self-closeness
numbers are finite.
\end{abstract}
\maketitle
\section{Introduction}
For a based CW complex $X$, the self-closeness number
$N(X)$, introduced by Choi and Lee \cite{CL}, is the
least nonnegative integer $k$ such that every self-map
inducing isomorphisms on homotopy groups through degree
$k$ is a homotopy equivalence.
The homology and cohomology versions of this invariant
were studied by Oda and Yamaguchi \cite{OY} and
Li \cite{Li}. Relations among homology self-closeness
numbers of spaces in cofibration sequences and homology
decompositions were further investigated by Dutta
\cite{Dutta}.

Yamaguchi \cite{Y} introduced the relative self-closeness
number of a map by considering self-maps of its source
that preserve the homotopy class of the given map.
Ren \cite{Ren} introduced the corresponding invariant
for self-maps of the target, called the secondary
relative self-closeness number, while Liu \cite{Liu}
considered the homology version of Yamaguchi's invariant.

In this paper, we study the homology versions of both
relative self-closeness numbers, focusing on their
relations with their homotopy counterparts and their
properties in cofibration sequences.

All spaces have simply connected CW homotopy type. Maps and homotopies are pointed and homology is integral unless specified. Write $[X,Y]$ for based homotopy classes. For $f:X\to Y$ write
\[
\A_L^0(f)=\{[h]\in[X,X]\mid fh\simeq f\},\qquad
\A_R^0(f)=\{[g]\in[Y,Y]\mid gf\simeq f\}.
\]
Write $\E_\varepsilon(f)$ for the equivalences in the respective monoid. For $\varepsilon=L,R$ we use the descending filtrations
\begin{align*}
\A_\varepsilon^0(f)&\supseteq\A_\varepsilon^1(f)\supseteq\A_\varepsilon^2(f)\supseteq\cdots,\\
\A_{\varepsilon,*}^0(f)&\supseteq\A_{\varepsilon,*}^1(f)\supseteq\A_{\varepsilon,*}^2(f)\supseteq\cdots.
\end{align*}
More explicitly, for $[v]\in\A_\varepsilon^0(f)$ we put
\begin{align*}
[v]\in\A_\varepsilon^k(f)&\iff \pi_j(v)\text{ is an isomorphism for all }j\le k,\\
[v]\in\A_{\varepsilon,*}^k(f)&\iff H_j(v)\text{ is an isomorphism for all }j\le k.
\end{align*}
The relative homotopy and homology self-closeness numbers are
\begin{align*}
 N_\varepsilon(f)&=\min\{k\ge0\mid\A_\varepsilon^k(f)=\E_\varepsilon(f)\},\\
 N_{\varepsilon,*}(f)&=\min\{k\ge0\mid\A_{\varepsilon,*}^k(f)=\E_\varepsilon(f)\}.
\end{align*}
An empty minimum is infinity. We call the cases $L$ and $R$ source-relative and target-relative, respectively. For all self-maps of $X$ we use $\A^k(X),\A_*^k(X),N(X),N_*(X)$.

The first question is how far the homological test can differ from the homotopy test. Both are imposed on the same monoid.
Recall that a group is \emph{Hopfian} if every surjective endomorphism of it is an automorphism. For $f:X\to Y$, put $Z_L=X$ and $Z_R=Y$.
\begin{theorem}[Comparison]\label{comparison}
For $\varepsilon=L,R$ and $k\ge0$,
\[
\A_{\varepsilon,*}^{k+1}(f)\subseteq\A_\varepsilon^k(f)
 \subseteq\A_{\varepsilon,*}^k(f),\qquad
N_\varepsilon(f)\le N_{\varepsilon,*}(f)\le N_\varepsilon(f)+1.
\]
If $\pi_j(Z_\varepsilon)$ is Hopfian for every $j\ge2$, the two filtrations agree at every stage. In particular, this holds if $Z_\varepsilon$ is of finite type, meaning that its integral homology is finitely generated in each degree.
\end{theorem}
To deduce equality of the two numbers, it suffices to check a condition at the critical degree.
\begin{theorem}[Equality in the critical degree]\label{critical}
Let $k=N_\varepsilon(f)$ be finite and positive. If $\pi_k(Z_\varepsilon)$ is Hopfian or $H_{k+1}(Z_\varepsilon)=0$, then $N_{\varepsilon,*}(f)=k$. In particular, a strict gap requires both a non-Hopfian group $\pi_k(Z_\varepsilon)$ and nonzero homology in degree $k+1$.
\end{theorem}

The difference of one does occur. For each of the two relative conditions every pair $(n,n+1)$ with $n\ge3$ is realized, whereas $(2,3)$ is excluded by the Hurewicz theorem.

We next consider a cofibration sequence $B\xrightarrow{i}X\xrightarrow{q}C$. If $gi\simeq i$, the homotopy extension property gives a representative of $g$ restricting to the identity on $B$. This yields bounds for the target-relative numbers. To control the source-relative number of $q$, we first assume that $B$ is a homotopy retract of $X$ via $i$.

\begin{theorem}[Target-relative bounds]\label{target}
For every cofibration sequence $B\xrightarrow{i}X\xrightarrow{q}C$ of simply connected CW complexes one has
\[
 N_{R,*}(i)\leq N_*(C),\qquad N_{R,*}(q)\leq N_*(\Sigma B).
\]
\end{theorem}

\begin{theorem}[A left homotopy inverse]\label{split}
Let $B\xrightarrow{i}X\xrightarrow{q}C$ be a cofibration sequence of simply connected CW complexes. If $i$ has a left homotopy inverse, then
\[
 N_{L,*}(i)=0,\qquad N_{L,*}(q)\le N_*(B).
\]
\end{theorem}

The latter estimate is attained by every pinch map $B\vee D\to D$ (Corollary~\ref{pinch}). If the hypothesis on $i$ is dropped, fixing $N_*(B)$ at any $k\ge2$ places no upper bound on $N_{L,*}(q)$, even for finite complexes.

\begin{theorem}[Realization for the cofiber map]\label{initialpairs}
For cofibration sequences of simply connected finite CW complexes the possible pairs $(N_*(B),N_{L,*}(q))$ form the set
\[
 \{(0,0)\}\ \cup\
 \bigl(\Z_{\ge2}\times(\{0\}\cup\Z_{\ge2})\bigr).
\]
Every pair admits a non-nullhomotopic cofiber map.
\end{theorem}

To obtain a bound when $i$ need not have a left homotopy inverse, we ask whether a self-map $h$ of $X$ satisfying $qh\simeq q$ can be completed to a self-map of the cofibration sequence. Even if $hi\simeq iu$ for some $u:B\to B$, the induced map on $C$ need not be a homology equivalence. Example~\ref{collapse} shows that $N_{L,*}(q)-N_*(B)$ can be arbitrarily large even when every $h$ admits such a restriction. This motivates the following condition.

Let $\C(i,q)$ consist of the classes $[h]\in\A_L^0(q)$ for which there exist $u:B\to B$ and a homotopy $hi\simeq iu$ inducing a homology equivalence on the mapping cone. The choice of homotopy is part of the existence assertion. Define
\[
c(i,q)=\min\{k\geq0\mid \A_{L,*}^k(q)\subseteq\C(i,q)\}.
\]
We always allow mapping cylinder replacements. The cone construction transports these data across equivalences of arrows, by composing the homotopies and the resulting maps of cones.

In particular $c(i,q)=0$ means every relative self-map admits such a completion. If even one relative self-equivalence fails to admit one, then $c(i,q)=\infty$. Write $(\mathrm C_s)$ for the condition $\A_{L,*}^s(q)\subseteq\C(i,q)$. It allows us to compare the actions on $B$ and $X$ by the homology exact sequence.
\begin{theorem}[Optimal compatibility bound]\label{bound}
One has
\[
N_{L,*}(q)\le\max\{N_*(B),c(i,q)\}.
\]
For spaces of finite type this gives $N_L(q)\le\max\{N(B),c(i,q)\}$. For every $k\ge2$ and $s\ge0$ there is a finite cofibration sequence satisfying $(\mathrm C_s)$ with $N_*(B)=k$, $q$ non-nullhomotopic and $N_{L,*}(q)=\max\{k,s\}$.   

In these examples one may take $c(i,q)=0$ for $s\le k$ and $c(i,q)=s$ for $s>k$.

\end{theorem}

Theorem~\ref{split} can give a sharp bound even when the compatibility index is infinite. The next result shows that a left homotopy inverse does not guarantee the existence of a homotopy restriction.
\begin{theorem}[Split inclusions with infinite compatibility index]\label{shear}
For every $n\ge3$ there is a cofibration sequence $B\xrightarrow{i}X\xrightarrow{q}C$ of simply connected finite CW complexes in which $i$ has a left homotopy inverse and
\[
 N_{L,*}(q)=N_*(B)=n,\qquad c(i,q)=\infty .
\]
One may take $q$ to be a pinch map for which some self-equivalence $h$ of $X$ satisfies $qh\simeq q$ but admits no $u:B\to B$ with $hi\simeq iu$.
\end{theorem}

This raises a realization question. Once both relative numbers of $q$ are fixed, which values of $c(i,q)$ can still occur? We seek to classify the triples

\[
(N_L(q),N_{L,*}(q),c(i,q)).
\]

The main difficulty is to prescribe the compatibility index
while keeping the two relative self-closeness numbers fixed.
To this end, we seek a construction of a cofibration sequence
\[
B\xrightarrow{r}X\xrightarrow{q}C
\]
for which
\[
\mathcal C(r,q)=\mathcal A_*^s(X)
\]
for a prescribed integer $s\geq 2$.
If, in addition, $q$ is nullhomotopic and
$\mathcal A_*^{s-1}(X)\neq\mathcal A_*^s(X)$,
then $c(r,q)=s$, while
\[
N_L(q)=N(X),\qquad N_{L,*}(q)=N_*(X).
\]

We use an \emph{integral homology truncation} $j:A\to X$ through degree $s$. This means that $j_*$ is an isomorphism in degrees at most $s$ and $H_t(A)=0$ for $t>s$. We choose $A$ simply connected with $\dim A\le s+1$. Section~\ref{trunc} gives the construction. The extra dimension allows us to impose the relations in $H_s(X)$ that may be missing from the $s$-skeleton. To detect the action of a self-map on these low-dimensional groups, we attach a product along $A\times\{*\}$ and set

\[
 B=X\cup_A(A\times S^d),\qquad r:B\to X,\qquad d\ge2,
\]
using the basepoint of the sphere and replacing $j$ by an inclusion. The map $r$ is the identity on $X$ and $j$ after projection on the product. Write $q$ for its cofiber map. Since $r$ has a section, $q$ is nullhomotopic.
\begin{theorem}[Completion and homology truncation]\label{main}
Put $G=H_{s+1}(X)$. There is a unique class $\kappa_j\in H^{s+1}(X;G)$ inducing $\id_G$ on homology and satisfying $j^*\kappa_j=0$. Then
\[
\C(r,q)=\{[h]\in\A_*^s(X)\mid j^*h^*\kappa_j=0\}.
\]
The obstruction $j^*h^*\kappa_j$ belongs to $\Ext^1_{\Z}(H_s(X),G)$. In particular, if this group vanishes, then $\C(r,q)=\A_*^s(X)$.
\end{theorem}

If $H_s(X)$ is free, the obstruction group vanishes. Under this hypothesis, whenever $\A_*^{s-1}(X)\supsetneq\A_*^s(X)$, this gives the desired index $s$. We use this observation to realize the positive finite indices in the following theorem. The cases $0$ and $\infty$ require separate constructions.

\begin{theorem}[Simultaneous realization]\label{joint}
For cofiber maps $q$ with finite $a=N_L(q)$ and $b=N_{L,*}(q)$ the triples $(a,b,c(i,q))$ are precisely those with
\[
(a,b)\in\{(0,0)\}\cup\{(n,n):n\ge2\}\cup\{(n,n+1):n\ge3\},
\]
\[c(i,q)\in\{0,\infty\}\cup\{2,\ldots,b\}.
\]
Every such triple admits a non-nullhomotopic cofiber map and finite-dimensional, countable CW models.
\end{theorem}

In particular, for fixed finite relative numbers with $b\ge2$, every integer from $2$ to $b$ occurs as the compatibility index, as do $0$ and $\infty$. If $a=b$, all these choices admit finite CW models. If $b=a+1$, Theorem~\ref{comparison} rules out finite-type models, but finite-dimensional countable models suffice.

Section~\ref{compare} proves the comparison theorem and constructs examples of strict inequality. Section~\ref{elementary} gives bounds for cofibrations and explains the role of a left homotopy inverse. Section~\ref{bounds} proves the optimal bound in Theorem~\ref{bound} and deduces Theorem~\ref{initialpairs}. Section~\ref{trunc} relates completion to homology truncation, and Section~\ref{realize} proves Theorem~\ref{joint}.

\section{Comparison and strict inequality}\label{compare}
\begin{proof}[Proof of Theorem~\ref{comparison}]
An isomorphism on homotopy through degree $k$ induces an equivalence on the $k$th Postnikov section, hence an isomorphism on homology through degree $k$. Conversely, a homology isomorphism through degree $k$ makes the relative homology of the mapping cylinder pair vanish through $k$. Successive applications of relative Hurewicz and the homotopy exact sequence give isomorphisms below $k$ and a surjection in degree $k$ on homotopy. For $k\ge2$ the surjection is invertible if the group is Hopfian, that is, every surjective endomorphism of it is an automorphism. This holds for finitely generated abelian groups, hence in the finite-type case by Serre's finiteness theorem. The low degrees are automatic. Intersecting with the prescribed monoid proves both filtration inclusions and the assertions on the numbers.
\end{proof}

For a simply connected rational space of finite rational type, each homotopy group is a finite-dimensional rational vector space. Its additive endomorphisms are rational linear, so the Hopfian hypothesis holds here as well.

\begin{proof}[Proof of Theorem~\ref{critical}]

Put $Z=Z_\varepsilon$ and take $[v]\in\A_{\varepsilon,*}^k(f)$. As above, $\pi_k(v)$ is onto and $\pi_j(v)$ is invertible for $j<k$. The first hypothesis gives injectivity in degree $k$. Under the second hypothesis the exact sequence
\[
 H_{k+1}(Z)\longrightarrow H_{k+1}(M_v,Z)
 \longrightarrow H_k(Z)\xrightarrow{v_*}H_k(Z)
\]
for the mapping cylinder with its domain copy of $Z$ gives $H_{k+1}(M_v,Z)=0$. Relative Hurewicz now gives $\pi_{k+1}(M_v,Z)=0$, again proving injectivity. Thus $[v]\in\A_\varepsilon^k(f)=\E_\varepsilon(f)$, as required.
\end{proof}

A value of one is impossible. The two zeroth stages are identical, and the two second stages coincide by Hurewicz. Thus $(2,3)$ is excluded. The following construction explains exactly where equality can fail.

\begin{lemma}\label{shift}
Let $n\ge3$ and let $V$ be a finite wedge of spheres of dimensions between $2$ and $n$, possibly a point. Put
\[
 U_n=\bigvee_{j<0}(S_j^2\vee S_j^{n-1})\ \vee\
       \bigvee_{j\ge0}(S_j^2\times S_j^{n-1}),\qquad T=U_n\vee V.
\]
Then $N(T)=n$ and $N_*(T)=n+1$.
\end{lemma}
\begin{proof}
Shift each indexed summand to its successor, using the bottom inclusion from the wedge to the product at $j=-1$, and fix $V$. Below the top degree the induced map permutes the indexed generators bijectively. In degree $n+1$ it is a unilateral shift, missing the first product class. The dimension bound gives $N_*(T)=n+1$ and Theorem~\ref{comparison} gives $N(T)\ge n$.

Let $W=T^{(n)}$. This is a wedge of spheres, including all of $V$. A self-map $g$ invertible on homotopy through $n$ may be taken cellular. It is invertible on homology through $n$. Since all cellular boundaries vanish, $g|_W$ is a homology equivalence and hence a homotopy equivalence. The pair $(T,W)$ is $n$-connected. By relative Hurewicz the boundary of the free group $\pi_{n+1}(T,W)$ sends the cell generators to $[x_j,y_j]$, $j\ge0$, where $x_j,y_j$ are the two inclusions in the $j$th pair. They are independent by pinching to each pair separately. Each mixed product has infinite order by the Hilton--Milnor theorem, also for two distinct two-spheres when $n=3$. Thus
\[
0\longrightarrow\pi_{n+1}(T,W)\longrightarrow\pi_n(W)
 \longrightarrow\pi_n(T)\longrightarrow0
\]
is exact. Naturality gives invertibility on the left, hence on $H_{n+1}(T,W)=H_{n+1}(T)$. Homological Whitehead finishes the proof.
\end{proof}

\begin{corollary}\label{pairs}
For each of the two relative conditions the possible pairs of homotopy and homology numbers are precisely the finite pairs of Theorem~\ref{joint} and $(\infty,\infty)$. All admit non-nullhomotopic representatives.
\end{corollary}
\begin{proof}
Use $T=U_n$ for strict inequality, $T=S^n$ for equal positive finite values, $T=*$ for zero and $T=\bigvee_{n\ge2}S^n$ for infinity. Take the projection $T\times S^m\to S^m$ on the left and the inclusion $S^m\to T\times S^m$ on the right, with $m\ge2$. In either case the action on homotopy is triangular with identity on the sphere diagonal and the other diagonal induced by the composite $v:T\to T\times S^m\to T\times S^m\to T$. Invertibility through $k$ implies that of $v$ through $k$, and invertibility of $v$ in all degrees implies equivalence. When $T$ is finite dimensional, choose $m>\dim T$. The homology through $\dim T$ is that of $T$ in positive degrees, so the same upper bound follows using $N_*(T)$. Products with the identity realize all lower bounds, including the infinite case. The homotopy formula for the projection is due to Choi \cite[Theorem~3.2]{Choi}.
\end{proof}

\section{Homology bounds for cofibrations}\label{elementary}
Throughout this section $B\xrightarrow{i}X\xrightarrow{q}C$ is a cofibration sequence of simply connected CW complexes. No finiteness assumption is needed. We use reduced homology in the exact sequences.

\begin{proof}[Proof of Theorem~\ref{target}]

Suppose $k=N_*(C)<\infty$ and choose $[g]\in\A_{R,*}^k(i)$. Replacing $i$ by a mapping cylinder inclusion, we may arrange $gi=i$ by homotopy extension. The induced map $v$ of $C$ acts on the middle term of the natural exact sequence
\[
 0\longrightarrow\operatorname{coker} H_j(i)
 \longrightarrow \widetilde H_j(C)
 \longrightarrow\ker H_{j-1}(i)\longrightarrow0 .
\]
The action on the right is the identity. For $j\leq k$, $g_*$ is invertible and fixes $\im H_j(i)$ pointwise, so it induces an automorphism on the left. Thus $v_*$ is invertible through degree $k$ and $v$ is an equivalence. The homology sequence of the cofibration now shows that $g$ is a homology equivalence and hence a homotopy equivalence. Apply this inequality to $X\xrightarrow{q}C\to\Sigma B$ to obtain the second one.
\end{proof}

For the source-relative number of $i$ a low-dimensional injectivity assumption is sufficient. If $k=N_*(B)<\infty$ and $H_j(i)$ is injective for $j\le k$, then $iu\simeq i$ forces $u_*=\id$ through degree $k$. Thus $N_{L,*}(i)=0$. The converse fails for the Hopf map $\eta:S^3\to S^2$. Indeed, $\eta u\simeq\eta$ forces $\deg u=1$ since $[\eta]$ has infinite order, although $H_3(\eta)=0$.

\begin{proof}[Proof of Theorem~\ref{split}]

Choose $r:X\to B$ with $ri\simeq\id_B$. Applying $r$ to $iu\simeq i$ proves the first equality. For the second assume $k=N_*(B)<\infty$ and let $[h]\in\A_{L,*}^k(q)$. Set $u=rhi$. Since $i_*$ is split injective, we have exact sequences
\[
 0\longrightarrow \widetilde H_j(B)\xrightarrow{i_*}
 \widetilde H_j(X)\xrightarrow{q_*}\widetilde H_j(C)\longrightarrow0 .
\]
The identity $q_*h_*=q_*$ implies that $h_*$ preserves $\ker q_*=\im i_*$. On this image $i_*r_*$ is the identity. Consequently $i_*u_*=h_*i_*$ in every degree, even though $iu\simeq hi$ need not hold. The vertical maps $u_*,h_*,\id$ give a morphism of the displayed sequence. Through degree $k$ the middle and right maps are invertible, so $u_*$ is invertible as well. It follows that $u$ is an equivalence. Applying the same sequence in every degree proves that $h$ is an equivalence.
\end{proof}

\begin{corollary}\label{pinch}
For the pinch map $q:B\vee D\to D$ one has $N_{L,*}(q)=N_*(B)$.
\end{corollary}
\begin{proof}
The inclusion of $B$ has a left inverse. Conversely, for each $l<N_*(B)$ choose $[u]\in\A_*^l(B)\setminus\E(B)$. Then $u\vee\id_D$ preserves $q$ and is a homology isomorphism through $l$. It fails to be an equivalence since the action on reduced homology is the direct sum of the two actions. This also covers $N_*(B)=\infty$.
\end{proof}

\begin{proof}[Proof of Theorem~\ref{shear}]
Fix $n\ge3$ and take
\[
 B=S_x^2\vee S_y^n,\qquad X=B\vee S_z^{n-1},\qquad
 i:B\hookrightarrow X,\qquad q:X\to S_z^{n-1}.
\]
Write $x,y,z$ for the inclusions of the indicated summands. Let $h$ fix $x,z$ and send $y$ to $y+[x,z]$. Then $qh\simeq q$ and $h$ is a homotopy equivalence since it acts identically on homology. If $hi\simeq iu$ for some $u$, pinching $X$ onto $S_x^2\vee S_z^{n-1}$ and evaluating on $y$ would express $[x,z]$ as a class coming from $S_x^2$. This is impossible by the Hilton--Milnor decomposition, in which the mixed product generates a separate infinite cyclic summand. Thus $[h]$ belongs to every filtration stage but admits no restriction. The index is infinite, while Corollary~\ref{pinch} gives $N_{L,*}(q)=n$.
\end{proof}

\section{Compatibility and the upper bound}\label{bounds}
For a given homotopy $hi\simeq iu$ write $v$ for the induced cone map. Since $vq\simeq qh\simeq q$, it fixes the image of $q_*$ pointwise. In reduced homology the cone sequence reads
\[
0\to\im H_{j+1}(q)\to\widetilde H_{j+1}(C)
  \to K_j\to0,\qquad K_j=\ker H_j(i).
\]
It follows that $v$ is a homology equivalence exactly when $u_*$ is invertible on every $K_j$. In particular this test is independent of the chosen homotopy once $u$ is fixed.

If $i_*$ is injective in every degree, all the groups $K_j$ vanish. Thus whenever each $[h]\in\A_L^0(q)$ admits some $u$ with $hi\simeq iu$, we have $c(i,q)=0$ and Theorem~\ref{bound} gives $N_{L,*}(q)\le N_*(B)$. Theorem~\ref{shear} shows why the existence of such a restriction must be checked even for a split inclusion.

\begin{proof}[Proof of the bound in Theorem~\ref{bound}]
Suppose $(\mathrm C_s)$ holds. We may assume $l=\max\{N_*(B),s\}$ finite. For $[h]\in\A_{L,*}^l(q)$ choose a completion as above. In the exact sequence
\[
0\to K_j\to H_j(B)\to\im H_j(i)\to0
\]
the first term has invertible action. For $j\le l$ the last term does too, since $h_*$ and its inverse preserve $\ker q_*=\im i_*$. Thus $u$ induces homology isomorphisms through $l$ and is an equivalence. The homology sequence then makes $h$ an equivalence. Taking the minimum over $s$ proves the bound, including the vacuous infinite case. The finite-type statement follows from Theorem~\ref{comparison}.
\end{proof}

\begin{example}\label{collapse}
The existence of a restriction alone does not suffice. Let $2\le m\le n$ and let $i:S^m\times S^n\to S^{m+n}$ collapse the wedge. We use the mapping cylinder of $i$ as usual. The next map $q$ is the suspension, up to sign, of the attaching Whitehead product of the top cell, so $q\simeq *$. Every self-map $h$ of $S^{m+n}$ admits a restriction up to homotopy. Indeed, for $\deg h=e$, the product of a degree $e$ map of $S^m$ with $\id_{S^n}$ induces degree $e$ on the smash product.

The integral cohomology ring of $B=S^m\times S^n$ is generated in degrees at most $n$. An isomorphism through degree $n$ on homology therefore gives a surjection on cohomology and hence an isomorphism in all degrees. Collapsing the second factor gives the reverse inequality. Thus
\[
 N_*(B)=n,\qquad N_{L,*}(q)=m+n .
\]
In fact $c(i,q)=m+n$. Theorem~\ref{bound} gives the lower bound. For the upper bound, a self-map invertible through degree $m+n$ has degree $\pm1$, so the product restriction just constructed is an equivalence. The induced cone map is then an equivalence by the homology exact sequence. Consequently the excess over $N_*(B)$ can be arbitrarily large even when every self-map admits a restriction.
\end{example}

\begin{lemma}\label{large}
Suppose $i:B\to X$ has a section and $X$ is finite dimensional. Compose $i$ with $X\hookrightarrow X\vee S^M$, $M>\dim X+1$. The new cofiber map is non-nullhomotopic and has the same two source-relative numbers and compatibility index as the old one.
\end{lemma}
\begin{proof}
The new cone is $C_i\vee S^M$, with cofiber map null on $X$ and the identity onto the new summand. By cellular approximation any relative self-map restricts up to homotopy to a self-map $h$ of $X$, and it fixes the new homology generator. Conversely $h\vee\id$ works for every $h$. The homology test therefore reduces to $h$ in every degree. The homotopy test agrees below $M-1$ by cellular approximation. This suffices since $N(X)\le N_*(X)\le\dim X$. For compatibility, a restriction $u$ for $h$ gives one for the new map, and pinching to $X$ gives the converse. The kernels of the two initial arrows agree. The preceding kernel criterion thus applies at every homology stage.
\end{proof}

For sharpness we need a small absolute number together with a high-dimensional sphere retract. A single attaching map suffices. The proof uses integral loop homology to determine the degree on the top cell.

\begin{lemma}\label{onecell}
For $2\le k<s$ there is a finite simply connected complex $B$ with $N_*(B)=k$ and a retraction $p:B\to S^s$ such that a reflection of $S^s$ lifts up to homotopy to a self-equivalence of $B$.
\end{lemma}
\begin{proof}
Let $V=S_1^2\vee S_2^2\vee S_3^2$, $W=V\vee S^s$, with inclusions $x_1,x_2,x_3,y$. Define $U_0=x_3$, $U_{j+1}=[x_2,U_j]$ and $T=U_{s-1}\in\pi_{s+1}(V)$. Attach a single cell
\[
 P=W\cup_{\alpha} e^{s+2},\qquad \alpha=[x_1,y]+T.
\]
The pinch to $S^s$ extends to a retraction $p_0:P\to S^s$. In fact the composite with the attaching map is null. We claim that any self-map of $P$ invertible on $H_2$ is an equivalence.

Take a cellular representative $f$. Write $A:V\to V$ for its restriction, a homotopy equivalence by hypothesis. On $W$ we have $f_*y=dy+z$ with $z\in\pi_s(V)$, since mixed Whitehead products involving $y$ start in degree $s+1$. Equivalently the inclusion $W\to V\times S^s$ induces an isomorphism on $\pi_s$ by the relative cell dimensions. Write $m$ for the degree on the top cell. Relative Hurewicz and naturality of the boundary for $(P,W)$ give
\[
 [A_*x_1,dy+z]+A_*T=m([x_1,y]+T)
 \quad\text{in }\pi_{s+1}(W).
\]
Pinch away $S^s$, apply a homotopy inverse of $A$, and project by $\rho:V\to S_2^2\vee S_3^2$ killing $x_1$. This yields
\[
 \rho_*T=m\,\rho_*(A^{-1})_*T.
\]
Under adjunction and the Hurewicz map to loop homology, $\rho_*T$ gives an iterated graded commutator in the tensor algebra on the degree-one letters $X_2,X_3$ by the Bott--Samelson theorem for the loop space of a suspension. The word $X_2^{s-1}X_3$ has coefficient $\pm1$ by induction, so $m=\pm1$.

To determine $d$, let $x_1^*,y^*$ be the cohomology classes dual to the indicated spheres. Their product generates $H^{s+2}(P)$ up to sign, as is seen by collapsing $S_2^2\vee S_3^2$ to obtain $S_1^2\times S^s$ with degree one on the top cell. Now $f^*y^*=dy^*$, so $f^*(x_1^*y^*)$ is divisible by $d$. As $m=\pm1$, also $d=\pm1$. This proves the claim by homological Whitehead.

Take $B=P$ if $k=2$ and $B=P\vee S^k$ otherwise, extending $p_0$ constantly on the added sphere. For $k>2$ a self-map invertible through degree $k$ induces a self-map of $P$ by inclusion and pinch, invertible on $H_2$. The claim gives invertibility in the remaining degrees $s,s+2$, where the added sphere contributes nothing. Collapsing $S^k$ gives the lower bound. For $k=2$ the claim and the constant map give equality.

Finally reflect $x_1$ and $y$ and fix $x_2,x_3$. The resulting map of $W$ preserves $\alpha$ and extends to a self-equivalence $u$ of $P$. Its composite with $p_0$ agrees on $W$ with the reflection after $p_0$. The two extensions over the disk differ by the action of $\pi_{s+2}(S^s)$. Lift a correcting element along the section of $p_0$ and modify $u$ by pinching an interior sphere of the disk. This leaves the map on $H_2$ unchanged, hence preserves equivalence, and gives the desired homotopy relative to $W$. Extend by the identity on the optional sphere.
\end{proof}

\begin{proof}[Proof of sharpness in Theorem~\ref{bound}]
When $s\le k$, use $i=\id_{S^k}$ and Lemma~\ref{large}. When $s>k$, take the retraction $p$ of Lemma~\ref{onecell} as initial arrow. Its cofiber map is null, so its source-relative homology number is $s$. A self-map of $S^s$ invertible through degree $s$ has degree $\pm1$. The identity lifts, and the lemma gives an equivalence lifting the reflection. The homology exact sequence makes the induced cone map an equivalence, proving $(\mathrm C_s)$. The upper bound forces the index to be $s$. Apply Lemma~\ref{large} to make the cofiber map non-nullhomotopic.
\end{proof}

We can now determine the possible values of $N_{L,*}(q)$ for a prescribed $N_*(B)$ if no condition is imposed on the completion.

\begin{proof}[Proof of Theorem~\ref{initialpairs}]

Neither number can equal one. If $N_*(B)=0$, the constant map is an equivalence, so $B$ is contractible and $q$ is an equivalence. The sequence $*\to S^2\xrightarrow{\id}S^2$ realizes $(0,0)$.

Fix $k\ge2$. The examples proving sharpness in Theorem~\ref{bound} realize $(k,b)$ for all $b\ge k$ by taking $s=b$. For $2\le b<k$ use the retraction $S^b\vee S^k\to S^b$ collapsing the second sphere. Its cofiber map is nullhomotopic, so the relative number is $b$. For $b=0$ use $S^k\to *$. Both arrows have a section and $N_*(B)=k$, as follows by collapsing the top sphere and using the homology dimension bound. Apply Lemma~\ref{large} to make the cofiber maps non-nullhomotopic without changing the numbers.
\end{proof}

\section{Homology truncations and completion}\label{trunc}
The lack of functoriality of homology truncations is classical. See Banagl \cite[Chapter 1]{Banagl}, in particular the Moore space example in Section 1.1. We identify exactly how this issue enters completion for the arrow $r$.

To construct $A$, start with $X^{(s)}$. Choose a basis of the free subgroup $\im\partial_{s+1}$ of cellular $s$-chains and lift its elements to cellular $(s+1)$-chains. By relative Hurewicz for $(X^{(s+1)},X^{(s)})$, each lift is represented by a relative disk. Attach one cell per basis element along its boundary and extend the inclusion by these disks. The top cellular differential is injective with image $\im\partial_{s+1}$, giving exactly the stated homology. All statements about pairs below use the mapping cylinder.

\begin{lemma}\label{compression}
For a map $v:A\to X$ there exists $w:A\to A$ with $jw\simeq v$ if and only if $v^*\kappa_j=0$.
\end{lemma}
\begin{proof}
The homology sequence gives $H_i(X,A)=0$ for $i\le s$ and $H_{s+1}(X,A)=G$ canonically. By relative Hurewicz the pair is $s$-connected and $\pi_{s+1}(X,A)=G$. Let $\widetilde\kappa$ be the relative class corresponding to $\id_G$ by universal coefficients. Its absolute image is $\kappa_j$. Uniqueness follows since the map $H_{s+1}(X)\to H_{s+1}(X,A)$ is an isomorphism and every class vanishing on $A$ lifts to the relative group.

For detail on sufficiency, represent the relative class by a map $X\to K(G,s+1)$ constant on $A$, and let $P$ be its homotopy fiber. The canonical lift $A\to P$ is $(s+1)$-connected. Indeed compare the pair $(X,A)$ with $(K(G,s+1),*)$. The induced homomorphism is an isomorphism on relative homotopy through $s+1$ and onto in degree $s+2$, as the target group there vanishes. Equivalently the map from the homotopy fiber of $j$ to $\Omega K(G,s+1)$ is an isomorphism through $s$ and onto in degree $s+1$. Its homotopy fiber is the homotopy fiber of $A\to P$ by the pasting law for homotopy pullbacks. If $v^*\kappa_j=0$, then $v$ lifts to $P$ and the dimension bound on $A$ permits a further lift up to homotopy to $A$. Necessity follows by restriction.
\end{proof}

\begin{proof}[Proof of Theorem~\ref{main}]
Let $K_i=\ker H_i(r)$. Splitting by the section and passing to the quotient by $X$ identifies $K_{k+d}$ with $H_k(A)$ via cross product with the fundamental class of $S^d$, for $k\ge0$, with all lower kernels zero. Since $r_*$ is surjective, the cone boundary identifies reduced cone homology with the shifted kernel. Hence a completion is admissible precisely when $u_*$ is invertible on $K_*$.

Let $t\in H^d(B;\Z)$ be the class from projection to the sphere, constant on $X$. Up to a fixed degree sign the map
\[
K_{k+d}\longrightarrow H_k(X),\qquad z\longmapsto r_*(t\cap z)
\]
is $j_*$ under the above identification. If $ru\simeq hr$ and $u_*$ is invertible on $K_*$, splitting cohomology by the section gives $u^*t=\epsilon t+r^*\beta$ for $\epsilon=\pm1$, by evaluation on $K_d$. Naturality of cap products gives
\[
r_*(t\cap u_*z)=h_*r_*(u^*t\cap z)=\epsilon h_*r_*(t\cap z).
\]
The term involving $\beta$ vanishes since $r_*z=0$. It follows that $h_*$ is invertible through $s$.

To recover the obstruction, note that $t\smile r^*\kappa_j=0$. Indeed it restricts to zero on $X$ and on the product, and these restrictions jointly detect cohomology by Mayer--Vietoris since the product retracts onto $A$. Pulling back by $u$ gives
\[
0=\epsilon t\smile r^*h^*\kappa_j+r^*(\beta\smile h^*\kappa_j).
\]
Restriction to $X$ kills the first term, so the second vanishes. On $A\times S^d$ the first term is, up to sign, the external product of $j^*h^*\kappa_j$ with the sphere generator. This product is injective for arbitrary coefficients by slanting with the fundamental class. Thus $j^*h^*\kappa_j=0$.

Conversely Lemma~\ref{compression} gives $hj\simeq jw$. Since $h_*$ is invertible through $s$, $w$ is a homology equivalence. By homotopy extension replace $h$ on the mapping cylinder by a representative restricting to $w$ on $A$. Glue this representative to $w\times\id$ on the product. The resulting $u$ preserves the square and acts on the shifted kernel by $w_*$. Finally $H^{s+1}(A;G)=\Ext^1_{\Z}(H_s(X),G)$ by universal coefficients.
\end{proof}
\begin{corollary}\label{finiteindex}
Suppose $N_*(X)<\infty$. In Theorem~\ref{main}, $c(r,q)$ is infinite precisely when some self-equivalence of $X$ fails to preserve $\kappa_j$ in the sense that $j^*h^*\kappa_j\ne0$.
\end{corollary}
\begin{proof}
An equivalence lies in every stage. Conversely at stage $N_*(X)$ all self-maps in the filtration are equivalences and $q$ is null.
\end{proof}

Here is an application of the classical failure of functoriality illustrated in \cite[Section 1.1]{Banagl}. Let $A=S^s\cup_p e^{s+1}$ for a prime $p$ and $X=A\vee S^{s+1}$ with the evident $j$. The class $\kappa_j$ comes from the sphere. Pinch the interior of the top disk of $A$ to add to the inclusion $A\to X$ the quotient $A\to S^{s+1}$ followed by the second inclusion, and fix the sphere. The resulting $h$ induces the identity on homology. However $j^*h^*\kappa_j$ generates $H^{s+1}(A;\Z)=\Z/p$, by cellular cohomology. Hence $c(r,q)=\infty$ even though $h$ acts trivially on integral homology. This example concerns this particular truncation construction. It does not rule out other descriptions of the filtration.
\begin{example}\label{stageillustration}
To see why the filtration must change in degree $s$, fix $2\le s<n$. Start with $X_0=S^n$ and the truncation $*\to X_0$. Then $\A_*^s(X_0)=[X_0,X_0]$, so Theorem~\ref{main} gives index zero. Now take $X=S^s\vee S^n$ and $A=S^s$. The resulting arrow is
\[
 r:(S^s\times S^d)\vee S^n\longrightarrow S^s\vee S^n .
\]
It projects the product onto its first factor and fixes the $n$-sphere. Since $H_s(X)$ is free, a self-map admits a completion precisely when it has degree $\pm1$ on $H_s(X)$. Collapsing the $s$-sphere shows that the preceding stage is strictly larger. Thus the index has changed from zero to $s$, while both relative numbers remain $n$. Indeed, collapsing the $n$-sphere preserves homotopy groups below $n$ by cellular approximation, and homology through $n$ detects equivalences. Lemma~\ref{large} makes both cofiber maps non-nullhomotopic.
\end{example}

\section{Simultaneous realization}\label{realize}
\begin{proof}[Proof of Theorem~\ref{joint}]
The numerical conditions on $a,b$ follow from Section~\ref{compare}. Since the zeroth and first homology stages coincide, $c=1$ is impossible. Once stage $b$ is reached, all stages equal $\E_L(q)$. If any stage satisfies the completion condition, stage $b$ therefore satisfies it as well.

First let $b>0$. For $(n,n)$ start with $T=S^n$ and for $(n,n+1)$ with $T=U_n$ from Lemma~\ref{shift}. To realize zero index take the identity of $T$. For $2\le s\le b$, if $s<b$ put $X=T\vee S^s$ and otherwise put $X=T$. The two numbers of $X$ are unchanged by Lemma~\ref{shift} or the elementary wedge calculation for spheres. All cellular boundaries are zero. Thus $A=X^{(s)}$ is an integral truncation, and $H_s(X)$ is free. By Theorem~\ref{main} the admissible maps are precisely $\A_*^s(X)$. When $s<b$, collapsing the added sphere shows strict inclusion in the preceding stage. When $s=b$, strictness follows from minimality of $b$. Thus $c=s$.

For infinite index take $X=T\vee S_x^2\vee S_y^2$ and $B=T\vee(S_x^2\times S^d)\vee S_y^2$ with $d>\dim X$. Project away the $d$-sphere to obtain $r$. The two numbers of $X$ remain $a,b$. Let $h$ interchange the two added spheres. With $t$ the new degree-$d$ class and $y^*$ the second sphere class, $t\smile r^*y^*=0$. An admissible lift would send $t$ to $\pm t$ and $r^*y^*$ to $r^*x^*$. Their product is nonzero, a contradiction. Lemma~\ref{large} makes the cofiber map non-null in all the preceding constructions.

For $(0,0,0)$ use $*\to S^2\xrightarrow{\id}S^2$. It remains to realize $(0,0,\infty)$. Put
\[
 Z=S_y^3\vee S_z^2,\qquad B=(S_y^3\times S_t^d)\vee S_z^2,
 \qquad X=Z\times S^M,\qquad M>d+3,\quad d>3.
\]
Let $i$ be projection to $Z$ followed by the inclusion. The cofiber map $q$ is nonzero on $H_M$ and is null on $Z$ since the projection has a section. Hence $q$ factors up to homotopy through $\pi:X\to X/Z$. The exact sequence puts the class $w$ of $S^M$ and every product $vw$, $v\in\widetilde H^*(Z)$, in $\im q^*$. Every relative self-map fixes these classes. Multiplication by $w$ is injective on $H^*(Z)$, so the self-map fixes the whole cohomology ring and is an equivalence.

On $Z$ let $g$ fix $z$ and send $y$ to $y+[z,z]$. This is an equivalence, and $h=g\times\id$ preserves $q$. Indeed $X/Z$ splits naturally up to homotopy as $S^M\vee\Sigma^M Z$: pinch the sphere coordinate, project to $S^M$ on one copy and to the smash product on the other. This map is a homology equivalence by K\"unneth, and the suspended Whitehead product vanishes. Consequently $\pi h\simeq\pi$.

Suppose a completion exists. The kernel test forces its map $u$ on $B$ to have degree $\pm1$ on $H_d(B)$. Pinch $B$ to $S_z^2\vee S_t^d$ by projection on the product. The images of $u_*y,u_*t$ under this pinch are $[z,z]$ and $\pm t$, respectively. Indeed projection to $Z$ determines their $z$ components, and no mixed bracket occurs through degree $d$. The relation $[y,t]=0$ would give $[[z,z],t]=0$. Rationally this bracket is nonzero in the free graded Lie algebra on the desuspended classes: its tensor expansion contains $2z^2t$ up to sign. Thus this equivalence admits no completion and $c=\infty$.
\end{proof}

\begin{corollary}\label{four}
For each positive finite pair $(a,b)$ of Theorem~\ref{joint} and every integer $k>b$, all the indicated indices occur with $N_*(B)=k$.
\end{corollary}
\begin{proof}
For $s=0$ take the pinch $T\vee S^k\to T$ and extend each self-map by the identity on the last sphere. For finite positive $s$ take $d=k$ in the skeleton construction. For infinite index take $d=k$ in the two-sphere interchange construction. In all cases the classes in degrees above $k$ are exactly the shifted positive homology of the subcomplex used for the product (empty for the pinch). Collapsing the new sphere coordinate gives the lower bound. For the upper bound any self-map invertible through $k$ acts by a sign on the new degree-$k$ cohomology generator. Capping with it identifies degree $k+j$ homology with the image of the product subcomplex in degree $j$ for $j>0$. In the skeleton case this image is the entire group for $j\le s$, so naturality gives the result. In the interchange case the image is a primitive cyclic subgroup of $H_2(X)$ preserved by the automorphism. Its generator must go to a primitive element of that subgroup, hence to a generator. This proves the upper bound in all cases. Apply Lemma~\ref{large}.
\end{proof}
The range for $k\le b$ under strict inequality is not determined here.

\end{document}